\documentclass[12pt]{amsart}
\usepackage[normalem]{ulem}
\usepackage{lineno}
\usepackage{soul}
\usepackage{graphicx}
\usepackage{amssymb, amsmath, amsthm, euscript}
\usepackage[dvipsnames]{xcolor}

\usepackage{amscd}
\usepackage{pdfpages}
\usepackage[hidelinks]{hyperref}
\usepackage{tikz-cd}
\usepackage{bbm}

\usepackage{enumitem}
\setlist[enumerate]{label=$($\textsl{\alph*}$)$}

\usepackage[english]{babel}
\usepackage{mathtools}
\usepackage{makecell}

\usepackage[section]{placeins}
\numberwithin{equation}{section}

\newtheoremstyle{theor}{6pt plus 1pt minus 1pt}{6pt plus 1pt minus 1pt}{\slshape}{}{\bfseries}{.}{5pt plus 1pt minus 1pt}{}
\newtheoremstyle{def}{6pt plus 1pt minus 1pt}{6pt plus 1pt minus 1pt}{}{}{\bfseries}{.}{5pt plus 1pt minus 1pt}{}
\newtheoremstyle{rmk}{6pt plus 1pt minus 1pt}{6pt plus 1pt minus 1pt}{}{}{\bfseries}{.}{5pt plus 1pt minus 1pt}{}
\newtheoremstyle{claim}{6pt plus 1pt minus 1pt}{6pt plus 1pt minus 1pt}{\slshape}{}{\bfseries}{.}{5pt plus 1pt minus 1pt}{}

\theoremstyle{theor}
\newtheorem{newstatement}{newstatement}[section]
\newtheorem{lemma}[newstatement]{Lemma}
\newtheorem{theorem}[newstatement]{Theorem}

\newtheorem{proposition}[newstatement]{Proposition}

\theoremstyle{def}
\newtheorem{definition}[newstatement]{Definition}

\theoremstyle{rmk}
\newtheorem{remark}[newstatement]{Remark}

\newtheorem*{example*}{Example}

\theoremstyle{claim}

\theoremstyle{theor}
\newtheorem{thm}{Theorem}

\newtheorem{cor}[thm]{Corollary}

\expandafter\let\expandafter\oldproof\csname\string\proof\endcsname
\let\oldendproof\endproof
\renewenvironment{proof}[1][\proofname]{%
  \oldproof[\slshape #1]%
}{\oldendproof}
\def\provedboxcontents#1{$\square$}

\makeatletter
\newsavebox\myboxA
\newsavebox\myboxB
\newlength\mylenA

\newcommand*\xoverline[2][0.75]{%
    \sbox{\myboxA}{$\m@th#2$}%
    \setbox\myboxB\null
    \ht\myboxB=\ht\myboxA%
    \dp\myboxB=\dp\myboxA%
    \wd\myboxB=#1\wd\myboxA
    \sbox\myboxB{$\m@th\overline{\copy\myboxB}$}
    \setlength\mylenA{\the\wd\myboxA}
    \addtolength\mylenA{-\the\wd\myboxB}%
    \ifdim\wd\myboxB<\wd\myboxA%
       \rlap{\hskip 0.5\mylenA\usebox\myboxB}{\usebox\myboxA}%
    \else
        \hskip -0.5\mylenA\rlap{\usebox\myboxA}{\hskip 0.5\mylenA\usebox\myboxB}%
    \fi}
\makeatother

\newcommand{\R}{\mathbb{R}}
\newcommand{\Z}{\mathbb{Z}}
\newcommand{\N}{\mathbb{N}}
\newcommand{\C}{\mathbb{C}}

\newcommand{\Bd}{\partial}
\DeclareMathOperator{\Int}{Int}

\newcommand{\cs}{\mathbin{\#}}
\newcommand{\bcons}{\mathbin{\natural}}
\DeclareMathOperator{\Cl}{Cl}

\renewcommand{\:}{\,{:}\;}

\newcommand{\SO}{\mathrm{SO}}

\DeclareMathOperator{\Mod}{Mod}
\DeclareMathOperator{\Diff}{Diff}

\newcommand{\bcup}{\mathop{\scalebox{1.4}{\ensuremath{\cup}}}\limits}

\let\geq\geqslant

\begin{document}

\author{Sebasti\'an M. Camponovo and Daniele Zuddas}

\title[LEFSCHETZ OPEN BOOKS]{ON THE EXISTENCE OF LEFSCHETZ OPEN\\[2pt]
BOOK DECOMPOSITIONS OF 4-MANIFOLDS}

\address{Dipartimento di Matematica, Informatica e Geoscienze, Università degli Studi di Trieste, Via Valerio 12/1, 34127
Trieste, Italy}

\email{sebastianmatias.camponovo@phd.units.it}
\email{dzuddas@units.it}



\begin{abstract} Building on work of Etnyre and Fuller, we show that every closed connected oriented smooth 4-manifold $M$ admits an a\-chi\-ral Lefschetz fibration over the sphere defined on the complement of an arbitrary null-ho\-mol\-o\-gous curve, near which the fibration is a projection map. As a consequence, the connected sum of $M$ with at least one of the two $S^2$-bundles over $S^2$ admits an achiral Lefschetz fibration over the sphere.
\end{abstract}

\maketitle

\section{Introduction}\label{Introduction}

An important problem in 4-manifold topology is to determine which smooth 4-manifolds admit a (possibly achiral) Lefschetz fibration over a surface. A classical result in this direction is due to Harer \cite{harer1979pencils}, who proved that every compact
connected oriented smooth 4-dimensional 2-handlebody admits an achiral Lefschetz fibration over the disk with regular fiber a compact connected oriented surface with boundary. This was extended to the non-orientable case by Miller and Ozbagci \cite{MO2021}.

More recently, Etnyre and Fuller \cite[Proposition 5.1]{etnyre2006realizing} proved that every closed connected oriented smooth 4-manifold $M$ admits an achiral Lefschetz fibration with sections $f\colon M-L \to S^2$ defined on the complement of a certain closed curve $L \subset M$, and near $L$ the fibration $f$ is a projection map with respect to the product structure of a tubular neighborhood of $L$ in $M$.
In analogy with classical open book decompositions of 3-manifolds, and following Ghanwat, Pandit and Selvakumar \cite{ghanwat2022lefschetz}, we call such fibrations $f$ \textsl{Lefschetz open book decompositions} and call the curve $L$ the \textsl{binding} of $f$ (see Definition \ref{LOB/def}).

As a consequence of their result, Etnyre and Fuller proved that every closed connected oriented smooth 4-manifold admits an achiral Lefschetz fibration over the 2-sphere after performing surgery along a certain closed curve \cite[Theorem 1.1]{etnyre2006realizing}.

Our aim is to characterize the curves in a 4-manifold that occur as the binding of Lefschetz open book decompositions. Our main result is the following.

 \begin{thm}\label{finale}
Let $M$ be a closed connected oriented smooth 4-manifold. A closed, not necessarily connected,
oriented smooth curve $L\subset M$ is the binding of a Lefschetz open book decomposition of $M$ if and only if the homology class of $L$ vanishes in $H_1(M; \Z)$.
\end{thm}

It follows that the set of all elements of $\pi_1(M)$ that can be represented by the connected binding of a Lefschetz open book decomposition of $M$ is precisely the commutator subgroup $[\pi_1(M), \pi_1(M)]$. Indeed, this subgroup is the kernel of the
Hurewicz homomorphism $\pi_1(M) \to H_1(M;\Z)$. This is the four-dimensional analogue of a classical result of Harer \cite{Harer1982} on fibered knots in 3-manifolds.

Ghanwat, Pandit and Selvakumar in \cite[Theorem 5.10]{ghanwat2022lefschetz} proved that every closed oriented curve in a closed simply connected 4-manifold can be realized as the binding of a Lefschetz open
book decomposition. Our main result extends this to arbitrary fundamental groups,
showing that null-homology is the necessary and sufficient condition.

A Lefschetz open book decomposition $f\colon M - L \to S^2$ induces a framing on the binding $L$ as described in Section \ref{sec:framing}.

The following corollaries give a partial answer to Problem 4.120 of \cite{baykur2026k3}.

\begin{cor}\label{surgerycorollary1}
 Let $M$ be a closed connected oriented smooth 4-man\-i\-fold, and let $L\subset M$ be a closed, not necessarily connected, smooth curve. Suppose that $L$ admits an orientation with respect to which it is null-ho\-mol\-o\-gous in $M$.
Consider any framing on $L$ which is induced by a Lefschetz open book decomposition on $M$ with binding $L$. Then the 4-manifold $M_L$ obtained by surgery on $M$ along $L$ with respect to this framing admits an achiral Lefschetz fibration over $S^2$ with $|\pi_0(L)|$ pairwise disjoint sections of self-intersection zero.
\end{cor}

\begin{proof}
Consider a Lefschetz open book decomposition $f\colon M-L \to S^2$ with binding $L$ whose existence is guaranteed by Theorem \ref{finale}. Then, by using the local model $q_L$ of $f$ near $L$ (see Section \ref{sec:LOB} below), we can define an achiral Lefschetz fibration $\tilde f \colon M_L \to S^2$ which coincides with $f$ over the complement of a tubular neighborhood of $L$ in $M$. The fibers of $\tilde f$ can be obtained by capping off the pages of $f$ with 2-disks. Every section of $f$ yields a corresponding section of $\tilde f$ with the same self-intersection. By looking at the local model $q_L$ we find a section of $f$ of self-intersection zero near every connected component of $L$.
\end{proof}

\begin{cor}\label{surgerycorollary2}
Let $M$ be a closed connected oriented smooth 4-man\-i\-fold. Suppose that the intersection form of $M$ is even. Then the connected sum $M \cs (S^2 \times S^2)$ admits an achiral Lefschetz fibration over $S^2$ with a section of self-intersection zero.
\end{cor}

\section*{Acknowledgements}

The authors are members of GNSAGA, Istituto Nazionale di Alta Matematica ``Francesco Se\-veri'', Italy. 

\section*{AI Declaration}
The mathematical results of this paper were developed by the authors. ChatGPT (OpenAI, GPT-6.2) was used for linguistic revisions, bibliographic checks, and a general review of the mathematical content of the manuscript, including suggestions for clarifying some arguments.
In particular, ChatGPT pointed out an inaccuracy in the argument concerning the change of framing in
\cite{etnyre2006realizing}, which affected an earlier version of this paper. The authors subsequently examined the argument and independently confirmed the inaccuracy.
The authors have verified all mathematical arguments and take full responsibility for the contents of the paper.

\section{Background on Lefschetz fibrations on 4-manifolds}\label{sec:preliminaries}

We recall some basic definitions and facts about (achiral) Lefschetz fibrations. Our exposition follows \cite{etnyre2006realizing}. The topology of Lefschetz fibrations has been extensively studied by Kas \cite{kas1980handlebody}; further details are given in \cite[Chapter 8]{GS1999}.

Throughout this note we work in the smooth category. 

\begin{definition}\label{LFcpt}
Let $W$ be a compact connected oriented smooth 4-manifold and let $S$ be a compact connected oriented smooth surface. An \textsl{achiral Lefschetz fibration} on $W$ over $S$ is a smooth map $f \colon W \to S$ satisfying the following conditions:
\begin{enumerate}
    \item the critical set $\widetilde C_f$ of $f$ lies in the interior of $W$ and the critical image $C_f = f(\widetilde C_f)$ lies in the interior of $S$;\label{defa}

    \item the restriction $f| \colon W - f^{-1}(C_f) \to S - C_f$ of $f$ over the complement of the critical image $C_f$ is a surface bundle whose fiber $F$ is called the \textsl{regular fiber} of $f$. For every $y\in S$, we call $F_y = \Cl_W(f^{-1}(y))$ the \textsl{page} of $f$ over $y$;\label{defb}

    \item near each critical point, $f$ is modeled by the complex function $\C^2\to\C$ which takes $(z_1,z_2)$ to either $z_1z_2$ (\textsl{positive critical point}) or to $z_1\bar{z}_2$ (\textsl{negative critical point}).\label{defc}
\end{enumerate}
\end{definition}

We also require that the critical points occur in distinct fibers. This condition is not particularly restrictive as it can always be attained by a small perturbation of any given Lefschetz fibration.

\begin{remark}
In the above definition, condition \ref{defb} is redundant if $S$ is a closed surface, and conditions \ref{defa} and \ref{defb} are redundant if $W$ is a closed manifold (which implies that $S$ is also closed).
\end{remark}

The definition of Lefschetz fibration can be extended to the non-compact case as follows.

\begin{definition}\label{LFnoncpt}
A smooth map $f \colon W \to S$ from a non-compact connected oriented smooth 4-manifold $W$ to a compact connected oriented smooth surface $S$ is an \textsl{achiral Lefschetz fibration} if $W$ admits an exhaustion
\[W = \bcup_{j\in \N} W_j\] by compact connected
smooth 4-manifolds $W_j \subset W$, such that the restriction $f|_{W_j} \colon W_j \to S$ is an achiral Lefschetz fibration for all $j\in \N$.
\end{definition}

Given a Lefschetz fibration $f\colon W \to S$ with regular fiber $F$, we can consider the \textsl{monodromy representation}
\[\omega_f \colon \pi_1(S-C_f) \to \Mod(F)\] which takes values in the mapping class group of $F$.

If the base of $f$ is the disk $D^2$, we can consider the \textsl{total monodromy} of $f$, which by definition is $\omega_f([\Bd D^2]) \in \Mod(F)$.

\subsection*{Vanishing cycles}

Kas \cite{kas1980handlebody} proved that the monodromy of a small loop around a critical value of a Lefschetz fibration is a Dehn twist of the regular fiber around a simple closed curve called \textsl{vanishing cycle} which shrinks to a point as one approaches the corresponding singular fiber.

Given a Lefschetz fibration $f\colon W \to D^2$ with regular fiber a surface $F$ and critical points $p_1, \dots, p_n\in W$, once a Hurwitz system for the critical image is chosen, there are corresponding vanishing cycles $c_1, \dots, c_n \subset F$ that are unique up to ambient isotopy in $F$. Kas then proved that the total space $W$ admits a handle decomposition of the form \[W \cong (D^2 \times F) \cup H^2_1\cup \cdots \cup H^2_n,\] where the 2-handle $H^2_i$ corresponding to the critical point $p_i$ is attached to $D^2 \times F$ along a curve $c'_i \subset S^1 \times F \subset D^2 \times F$, which is a fiberwise displacement of the vanishing cycle $c_i$ in the trivial bundle $S^1 \times F\to S^1$, so that $c_1',\dots, c_n'$ occur in different fibers. The framing of $H^2_i$ is $\pm 1$ with respect to the fiber framing, where the sign $\pm$ is the opposite to that of $p_i$ as a critical point of $f$.

\begin{definition}\label{LF_equiv/def}
Two Lefschetz fibrations $f_1 \colon W_1\to S_1$ and $f_2 \colon W_2 \to S_2$ on connected oriented smooth 4-manifolds $W_1$ and $W_2$ over compact connected oriented smooth surfaces $S_1$ and $S_2$, respectively, are said to be \textsl{equivalent} if there are orientation-preserving diffeomorphisms $\varphi\colon W_1 \to W_2$ and $\psi \colon S_1 \to S_2$ such that $\psi \circ f_1 = f_2 \circ \varphi$.
\end{definition}

The following proposition is an immediate consequence of the long exact sequence of homotopy groups of a fiber bundle, see \cite[Proposition 8.1.9]{GS1999}.

\begin{proposition}\label{surgettività}
    Let $f\colon W \to S$ be a Lefschetz fibration on a connected smooth $4$-manifold $W$ over a connected surface $S$ and with regular fiber $F$. Then there is an exact sequence
    \[\pi_1(F)\overset{i_*}{\longrightarrow}\pi_1(W)\overset{f_*}{\longrightarrow}\pi_1(S)\overset{\Bd}{\longrightarrow} \pi_0(F)\overset{i_*}{\longrightarrow} \pi_0(W),\]
    where $i_*$ is induced by the inclusion map $F \hookrightarrow W$ and $\Bd$ is the connecting homomorphism.
    In particular, if $S$ is simply connected, then $i_* \colon \pi_1(F) \to \pi_1(W)$ is an epimorphism and $F$ is connected.
\end{proposition}

\section{Stabilizations of Lefschetz fibrations over the disk}\label{stab/disk/sec}

For generalities on Lefschetz fibrations over the disk, the reader is referred to \cite{APZ2013}.

Let $f\colon W\to D^2$ be a Lefschetz fibration on a compact connected oriented smooth 4-manifold $W$, with regular fiber $F$, and suppose that $\Bd F \neq \emptyset$.

Given a proper simple arc $c\subset F$, let $F'$ be the result of attaching an orientable band $B$ to $F$ at the endpoints of $c$, so we have $F' = F \cup B$.

\begin{figure}[ht]
    \includegraphics[scale=1.2]{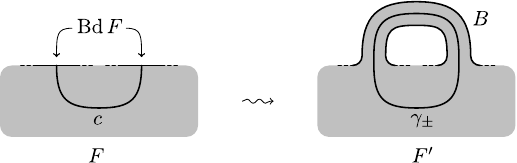}
    \caption{Stabilization of a Lefschetz fibration over the disk.}\label{fig:hopf}
\end{figure}

We now construct a Lefschetz fibration $f' \colon W' \to D^2$ on a 4-manifold $W'$, with regular fiber $F'$, having the same critical points and the same vanishing cycles of $f$ plus an extra (positive or negative) critical point whose vanishing cycle $\gamma_\pm$ is the simple curve obtained by capping off $c$ with the core of the band $B$, with respect to a suitable Hurwitz system, see Figure \ref{fig:hopf}.

We now observe that $W'$ can be obtained from $W$ by adding a 1-handle which is a thickening of the band $B$, together with a complementary 2-handle attached along the curve $\gamma_\pm$, so there is a diffeomorphism $W'\cong W$ and we can regard $f'$ as a Lefschetz fibration on $W$ as well. We say that $f'$ is a \textsl{stabilization} of $f$.

\section{Lefschetz open book decompositions of 4-manifolds}\label{sec:LOB}

We now describe the central objects of this paper, Lefschetz open book decompositions.

If $L$ is a closed smooth curve in an oriented smooth 4-manifold $M$ and $U\subset M$ is a closed tubular neighborhood of $L$ in $M$, then there is an orientation-preserving diffeomorphism $U\cong L \times D^3$ which takes $L$ to $L \times \{0\}$, and so $U-L \cong L \times (D^3 - \{0\}) \cong L \times S^2 \times {]}0,1]$.

We consider the canonical projection $q_L\colon L \times S^2 \times {]}0,1] \to S^2$.

\begin{definition}\label{LOB/def}
    Let $M$ be a closed connected oriented smooth $4$-manifold and let $L\subset M$ be a closed, not necessarily connected, smooth curve. A \textsl{Lefschetz open book decomposition} of $M$ with \textsl{binding} $L$ is an achiral Lefschetz fibration $f\colon M - L \to S^2$ which, in a tubular neighborhood of $L$, is modeled by the projection $q_L$.
    For every $y\in S^2$, we call $F_y = \Cl_M(f^{-1}(y))$ the \textsl{page} of $f$ over $y$.
\end{definition}    

It follows that $F_y \subset M$ is a smooth compact connected surface if $y$ is a regular value of $f$, while it has exactly one nodal singularity in its interior if $y$ is a critical value of $f$. In all cases we have $L = \Bd F_y$.

The page $F_y$ can be oriented canonically by using the orientations of $M$ and of $S^2$, and the local product structure for $f$ away from $L$ and the critical points. We also orient $L$ as the boundary of $F_y$ (this orientation is independent of $y$).

\begin{remark}\label{surjective/rmk}
    If $f\colon M - L \to S^2$ is a Lefschetz open book decomposition with regular page $F$, then the homomorphism induced by the inclusion map $i_*\colon \pi_1(F) \to \pi_1(M)$ is an epimorphism. Indeed, by Proposition \ref{surgettività}, $\Int F$ is $\pi_1$-surjective in $M-L$, and moreover the inclusion map induces an isomorphism $\pi_1(M-L) \cong \pi_1(M)$.
\end{remark}

The following result is essentially due to Etnyre and Fuller, who stated it in Proposition 5.1 in \cite{etnyre2006realizing} (see also the proof of Theorem 1.1 therein). It establishes the existence of Lefschetz open book decompositions on every closed connected oriented smooth 4-manifold. Even though it was originally not stated as follows, we prefer to rephrase it by using our terminology. Remarkably, Etnyre and Fuller proved this theorem by using 3-dimensional contact topology.

\begin{theorem}[\cite{etnyre2006realizing}]\label{EFthm:label}
Let $M$ be a closed connected oriented smooth 4-manifold. Then there exists a closed curve $L\subset M$ and a Lefschetz open book decomposition $f\colon M-L \to S^2$.
\end{theorem}

\begin{definition}\label{LOP_equiv/def}
Two Lefschetz open book decompositions $f_1 \colon M_1 - L_1 \to S^2$ and $f_2 \colon M_2 - L_2 \to S^2$ on closed connected oriented smooth 4-manifolds $M_1$ and $M_2$ with bindings $L_1$ and $L_2$, respectively, are said to be \textsl{equivalent} if there are orientation-preserving diffeomorphisms $\varphi\colon M_1 \to M_2$ and $\psi \colon S^2 \to S^2$ such that $\varphi(L_1) = L_2$ and \[\psi \circ f_1 = f_2 \circ \varphi|_{M_1-L_1}.\]
\end{definition}

\begin{proposition}\label{LOP_unique/prop}
Let $M_0$ be a compact connected oriented smooth 4-manifold with boundary and let $f_0 \colon M_0 \to D^2$ be an achiral Lefschetz fibration whose regular fiber is a connected oriented surface $F$ with non-empty boundary. Suppose that the total monodromy of $f_0$ is the identity. Then there exists a closed connected oriented smooth 4-manifold $M$ that contains $M_0$, a closed curve $L\subset M-M_0$ and a Lefschetz open book decomposition $f\colon M - L \to S^2$ with binding $L$ such that the following properties are satisfied
\begin{enumerate}
\item the restriction of $f$ to $M_0$ coincides with $f_0$ up to an embedding $D^2 \hookrightarrow S^2$;\label{a/LOP_unique}
\item the critical set $\widetilde C_f$ is contained in $M_0$;\label{b/LOP_unique}
\item the regular fiber $F$ of $f_0$ is a strong deformation retract of the corresponding regular page of $f$.\label{c/LOP_unique}
\end{enumerate}
Moreover, such $f$ is unique up to equivalence of Lefschetz open book decompositions.
Conversely, every Lefschetz open book decomposition arises in this way, up to equivalence.
\end{proposition}

\begin{proof}
Let $D_0 \subset S^2$ be the image of an embedding $D^2 \hookrightarrow S^2$, and let $D_1 = S^2 - \Int D_0 \cong D^2$. Up to such embedding we can regard $f_0$ as a fibration over $D_0$.

Let $M_1 = F \times D_1$ and let $f_1\colon M_1 \to D_1$ be the canonical projection.

For $i=0,1$ we set
\begin{align*}
\Bd' M_i &= f_i^{-1}(\Bd D_i)\\
\Bd'' M_i &= \Bd M_i - \Int(\Bd' M_i) = \bigcup_{y\in D_i} \Bd f_i^{-1}(y).
\end{align*}
Notice that $f_i|_{\Bd' M_i} \colon \Bd' M_i \to \Bd D_i$ is a trivial $F$-bundle over the circle, while $f_i|_{\Bd'' M_i} \colon \Bd'' M_i \to D_i$ is a trivial $\Bd F$-bundle over the disk, whence 
$\Bd' M_i \cong F \times S^1$ and $\Bd'' M_i \cong \Bd F \times D^2$.

Then there is an orientation-reversing isomorphism of trivial $F$-bundles over the circle \[\varphi\colon \Bd' M_0 \to \Bd' M_1.\]

The isotopy class of the isomorphism $\varphi$ can be canonically identified with an element of $\pi_1(\Diff_0(F))$, where $\Diff_0(F)$ is the group of diffeomorphisms of $F$ which are isotopic to the identity. By a result of Earle and Schatz \cite{ES1970} (see also Gramain \cite{Gr1973}) we have that
\[\pi_1(\Diff_0(F)) \cong \begin{cases}
\Z & \text{if } \chi(F) = 0 \text{ or } 1;\\
0 & \text{if } \chi(F) < 0.
\end{cases}\]

If $\chi(F) = 0$ or $1$, we choose $\varphi$ such that its isotopy class corresponds to the trivial element of $\pi_1(\Diff_0(F))$.

We can then glue the two manifolds $M_0$ and $M_1$ by identifying $\Bd' M_0$ and $\Bd' M_1$ via $\varphi$, thus obtaining a smooth 4-manifold \[M_2 = M_0 \cup_\varphi M_1.\] Moreover, the two fibrations $f_0$ and $f_1$ give rise to a Lefschetz fibration 
\[f_2 = f_0 \cup_\varphi f_1 \colon M_2 \to D_0 \cup D_1 = S^2.\]
Then the Lefschetz fibration $f_2$ is uniquely determined up to equivalence, and moreover the restriction $f_2|_{\Bd M_2} \colon \Bd M_2 \to S^2$ is a trivial $\Bd F$-bundle. Therefore, there is an isomorphism of $\Bd F$-bundles over $S^2$ \[\psi\colon \Bd M_2 \to \Bd F \times S^2\]
that we use to construct the desired closed oriented smooth 4-manifold $M$ and the curve $L \subset M$, by setting 
\begin{align*}
M &= M_2 \cup_\psi (\Bd F \times D^3)\\
L &= \Bd F \times \{0\} \subset \Bd F \times D^3 \subset M.
\end{align*}

Finally, the Lefschetz fibration $f \colon M - L \to S^2$ is defined by $f_2$ on $M_2$ and by the projection $q_L$ on $(\Bd F \times D^3) - L = \Bd F \times (D^3 - \{0\})$.

We note that $M$ is independent of the choices made in the construction, because $M_2$ is independent of them and $\psi$ is a bundle isomorphism.

Next we prove the uniqueness of $f$ up to equivalence of Lefschetz open book decompositions.

Let $f' \colon M'-L' \to S^2$ be any Lefschetz open book decomposition of a closed connected oriented smooth 4-manifold $M'$ which contains $M_0$ and with binding $L' \subset M'$, for which conditions \ref{a/LOP_unique}, \ref{b/LOP_unique} and \ref{c/LOP_unique} of the statement are satisfied. In particular, $L' \subset M' - M_0$ by condition \ref{a/LOP_unique}. We denote by $F'$ the regular page of $f'$, and by condition \ref{c/LOP_unique} we have $F' \cong F$.

Up to an isotopy of $S^2$, we can assume that the embedding $D^2 \hookrightarrow S^2$ of condition \ref{a/LOP_unique} for $f'$ is the one that we considered above with image $D_0$. We consider again the splitting $S^2 = D_0 \cup D_1$. Then $D_0 = f'(M_0)$ and $C_{f'} \subset \Int D_0$ by conditions \ref{a/LOP_unique} and \ref{b/LOP_unique}.

It follows that the restriction of $f'$ over $D_1$ is a trivial bundle with fiber $\Int F'$, and we choose a trivialization $t \colon \Int F' \times D_1 \to (f')^{-1}(D_1)$. However, this does not necessarily restrict to a trivialization of $f_0$ over $\Bd D_0 = \Bd D_1$, but we will solve this issue.

By combining a trivialization of $f_0$ over $\Bd D_0$ with the trivialization $t$ we get an embedding of trivial bundles over the circle $F \times S^1 \hookrightarrow F' \times S^1$.

For every $y \in S^2$ let $F'_y$ be the page of $f'$ over $y$, and for every $y \in D_0$ let $F_y = f_0^{-1}(y)$.
We then have $F_y \subset \Int F'_y$ by condition \ref{a/LOP_unique} and moreover $F'_y - \Int F_y$ is a collar of $\Bd F'_y$ by condition \ref{c/LOP_unique}.

It follows that, using the product structure of the collar, we can construct a fibered isotopy of $M_0$ inside $M'$ which is the identity outside a collar of $\Bd M_0$ and such that the above embedding $F \times S^1 \hookrightarrow F' \times S^1$ becomes the obvious product embedding induced by the inclusion of $F$ in $F'$.

We now set $M'_1 = t(F \times D_1) \subset M$ and $f_1' = f'|_{M'_1} \colon M'_1 \to D_1$, which is clearly a trivial $F$-bundle over the disk.

Let $M_2' = M_0 \cup M_1'$. The map $f_2' = f'|_{M'_2} \colon M_2' \to S^2$ is a Lefschetz fibration with regular fiber $F$, and we set $F_y = (f_2')^{-1}(y)$, for all $y \in S^2$ (this definition of $F_y$ agrees with the above one over $D_0$).

Set also $U' = M' - \Int(M_0 \cup M'_1)$. Then we have
\[U' = \bigcup_{y\in S^2} (F'_y - \Int F_y)\] and so it is a tubular neighborhood of $L'$. Then there is a diffeomorphism $U' \cong L' \times D^3$ in such a way that $f'|_{U'-L'}$ is equivalent to the projection $q_{L'}$.
We have \[M' = M_0 \cup M'_1 \cup U'.\]

Notice that $M_1' \cong F \times D^2$ is a compact connected oriented 4-di\-men\-sion\-al 1-handlebody because $F$ is a compact connected oriented surface with non-empty boundary.

Up to rounding the corners, there is a diffeomorphism \[U' \cong L' \times D^2 \times [0,1]\] and up to this identification, $M_1' \cap U' \cong L' \times D^2 \times \{0\}$. This implies that $M_1' \cup U'$ is diffeomorphic to $M_1'$ and so it is again a compact connected oriented 4-dimensional 1-handlebody, whence \[M' \cong M_0 \cup_\Bd \left(\bcons_{b_1(F)} (S^1 \times D^3)\right).\]

A similar decomposition can be obtained for $M$. Then, a classical result by Laudenbach and Poénaru \cite{LP1972} implies that there exists a diffeomorphism $g\colon M \to M'$ which is the identity on $M_0$.

By using the product structure of $U'$ and of $M_1'$, we can modify $g$ over $M- M_0$ in order to become fiber-preserving, and in particular we have $g(L) = L'$. Then $f$ and $f'$ are equivalent.

For the converse, let $f\colon M-L \to S^2$ be any Lefschetz open book decomposition with regular page $F$ and binding $L$. We consider a tubular neighborhood $U$ of $L$ in $M$ where $f$ is equivalent to the projection $q_L$ as in Definition \ref{LOB/def}. Let $D_0 \subset S^2$ be a 2-disk that contains the critical image $C_f$ in its interior, and let $D_1 = S^2 - \Int D_0$.

Set $M_0 = f^{-1}(D_0) - \Int U$ and $M_1 = f^{-1}(D_1) - \Int U$. Then $f_0 = f|_{M_0} \colon M_0 \to D_0 \cong D^2$ is a Lefschetz fibration with regular fiber diffeomorphic to $F$, while $f_1 = f|_{M_1} \colon M_1 \to D_1$ is a trivial $F$-bundle over the disk. By applying the construction in the first part of the proof, we obtain a Lefschetz open book decomposition equivalent to $f$.
\end{proof}

\section{Framing}\label{sec:framing}

For a pair $(M, N)$ of a smooth manifold $M$ and a smooth submanifold $N$, we denote by $\nu(M, N)$ the normal bundle of $N$ in $M$.

Recall that a framing for $N$ in $M$ is a trivialization of the normal bundle $\nu(M,N)$ taken up to homotopy of trivializations.

The set of framings of a closed connected smooth curve in an oriented smooth 4-manifold is in a non-canonical bijection with $\pi_1(\SO(3))\cong \Z_2$, so in this case there are exactly two.

A Lefschetz open book decomposition induces a \textsl{framing} on the binding as follows.

Let $f\colon M-L \to S^2$ be a Lefschetz open book decomposition with binding $L$. By means of the local model $q_L$ near $L$, we can choose two distinct points $y_1, y_2\in S^2$ such that the pages $F_{y_1}$ and $F_{y_2}$ are nowhere tangent to each other along $L$. The normal bundle $\nu(M, L)$ has an orientation induced by the orientations of $M$ and of $L$, and $\nu(F_{y_i}, L)$ has an orientation induced by an interior vector to $L = \Bd F_{y_i}$ in $F_{y_i}$, for $i=1,2$. We can then decompose $\nu(M, L)$ as the direct sum of three trivial oriented line bundles
\[\nu(M, L) = \nu(F_{y_1}, L) \oplus \nu(F_{y_2}, L) \oplus \varepsilon,\] where $\varepsilon$ is the normal bundle of the subbundle $\nu(F_{y_1}, L) \oplus \nu(F_{y_2}, L)$ in $\nu(M, L)$. This gives a trivialization of $\nu(M, L)$ which is independent of the points $y_1$ and $y_2$ up to homotopy of trivializations, thus yielding a framing on $L$ which depends only on $f$.

\begin{remark}\label{framing/rmk}
In the setting of Proposition \ref{LOP_unique/prop}, there is an obvious isotopy between the binding $L$ of $f$ and the curve $L_0 = \Bd F\subset \Bd M_0$ given by an annulus in $F$. Up to this isotopy, any framing of $L$ in $M$ can be represented by a curve parallel to $L_0$ in $\Bd M_0\pmod{2}$. Therefore, the framing induced by $f$ on $L$ can be represented by a push-off of $L_0$ in $F\pmod 2$, or equivalently, by a push-off of $L$ in the regular page of $f\pmod{2}$.
\end{remark}

For a closed connected oriented curve $L$ in a smooth 4-manifold $M$, which bounds a compact connected oriented smooth surface $F\subset M$, there is a well-defined framing on $L$ induced by $F$ as follows. Start with the splitting \[\nu(M, L) = \nu(M, F)|_L \oplus \nu(F, L),\] where $\nu(F, L)$ is trivialized by an internal vector field on $F$ along $L$. Any two trivializations of $\nu(M, F)$ are homotopic to each other over $L$ because the change of basis matrix is a map $L \to \SO(2)$ which is the restriction of a map $F \to \SO(2)$ and then it is of degree zero. Therefore, by taking such a trivialization of $\nu(M, F)|_L$ together with the trivialization of $\nu(F, L)$ given by an internal vector field on $F$ along $L$, we get a well-defined framing on $L$ in $M$. We call this the framing on $L$ induced by $F$.

If $F'$ is another compact connected oriented surface with oriented boundary $L$, then difference between the two framings induced by $F$ and $F'$ on $L$ is given by 
\begin{equation}\label{framing/eqn}
\beta_M(\alpha, \alpha) \pmod 2,
\end{equation}
where \[\beta_M \colon H_2(M; \Z) \times H_2(M; \Z) \to \Z\]
is the intersection form of $M$, while \[\alpha = j_*^{-1}([F'] - [F]),\] where $j_* \colon H_2(M) \to H_2(M, L)$ is the canonical homomorphism of the long exact sequence in homology of the pair $(M,L)$, which is injective because $H_2(L;\Z) = 0$. In particular, the framing on $L$ induced by $F$ depends only on $[F] \in H_2(M,L)$.

Indeed, formula \eqref{framing/eqn} can be easily derived from Wu's formula \[\beta_M(\alpha, \alpha) = \langle w_2(M), \alpha\rangle \pmod 2\] and the fact that this is precisely the obstruction to extend a trivialization of the stable normal bundle of $F$ to that of $F'$.

More generally, if $L = \Bd F$ is not connected, one can construct a framing on $L$ in a similar way, but this is only defined up to simultaneous changes on an even number of connected components of $L$.

Let now $f\colon M-L \to S^2$ be a Lefschetz open book decomposition of a closed connected oriented smooth 4-manifold with binding $L \subset M$. We can see the framing on $L$ induced by $f$ as follows. Take a Riemannian metric on $M$ and consider a regular value $y\in S^2$. A positive basis of $T_y S^2$ can be uniquely lifted to a normal frame along the regular page $F_y$ (this is immediate away from $L$, and the lifted frame can be
rescaled near $L$ so as to extend smoothly across $L$ by means of the local model $q_L$), and this together with an interior vector field on $F_y$ along $L$ gives a framing on $L$ which coincides with the framing induced by $f$. Indeed, a homotopy of trivializations can be easily constructed by the Gram-Schmidt orthogonalization process.

It follows that for a connected $L$, the framing induced by $f$ coincides with the framing induced by any regular page $F_y$ as above. Then the above discussion together with an easy application of the Mayer-Vietoris homology exact sequence for computing the second homology of $M_L$, implies the following proposition.

\begin{proposition}\label{framing:prop}
Let $M$ be a closed connected oriented smooth 4-manifold and let $L\subset M$ be any closed connected oriented smooth curve such that $[L] = 0$ in $H_1(M; \Z)$. Suppose that the intersection form of $M$ is even. Then any two Lefschetz open book decompositions of $M$ with binding $L$ induce the same framing on $L$. Moreover, the 4-manifold $M_L$ obtained by surgery on $M$ along $L$ with respect to this framing has even intersection form.
\end{proposition}

Corollary \ref{surgerycorollary2} is an immediate consequence of Corollary \ref{surgerycorollary1} by taking as $L$ a closed connected null-homotopic curve, and then using Proposition \ref{framing:prop} above and \cite[Proposition 5.2.3]{GS1999}.

If instead the universal covering $\widetilde M$ of $M$ is not spin, then any two framings on a closed curve $L$ in $M$ are equivalent to each other (see Gompf and Stipsicz \cite[Proposition 5.2.4]{GS1999} and Kosanović \cite[Theorem B]{Kosanovic26}) and so in this case every framing on a null-homologous curve $L$ is induced by a Lefschetz open book decomposition.

\section{Stabilizations of Lefschetz open book decompositions}\label{sec:stabilizations_of_lefschetz_open_book_decompositions}

We now define \textsl{stabilizations of Lefschetz open book decompositions}. A particular case of this move was already exploited in \cite{ghanwat2022lefschetz}.

Let $f \colon M - L \to S^2$ be a Lefschetz open book decomposition of a closed connected oriented smooth 4-manifold $M$ with binding $L \subset M$ and regular page $F$.

As in Section \ref{stab/disk/sec} above, given a proper simple arc $c\subset F$, let $F'$ be the result of attaching an orientable band $B$ to $F$ along the endpoints of $c$.

\begin{figure}[htb]
    \centering
    \includegraphics[scale=1.2]{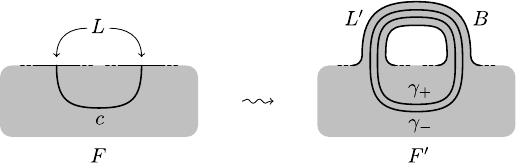}
    \caption{Stabilization of a Lefschetz open book decomposition.}
    \label{fig:stab}
\end{figure}

We construct a Lefschetz open book decomposition $f' \colon M' - L' \to S^2$ of a 4-manifold $M'$, with binding $L' \subset M'$ and regular page $F'$, having the same critical points and the same vanishing cycles of $f$ plus two extra critical points of opposite signs whose vanishing cycles $\gamma_+$ and $\gamma_-$ are simple curves in $F'$, parallel to each other, obtained as parallel push-offs of a cap off of $c$ with the core of the band $B$, with respect to a suitable Hurwitz system, see Figure \ref{fig:stab}.

\begin{figure}[htb]
    \centering
    \includegraphics[scale=1.25]{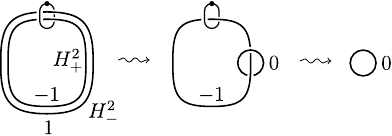}
    \caption{Handlebody description of a stabilization of a Lefschetz open book decomposition.}
    \label{fig:stab_handle}
\end{figure}

We now observe that $M'$ can be obtained from $M$ by inserting a 1-handle which is again a thickening of $B$, and two 2-handles $H^2_+$ and $H^2_-$ attached respectively along $\gamma_+$ and $\gamma_-$ with framings $-1$ and $1$ with respect to the fiber framing, as in the leftmost part of Figure \ref{fig:stab_handle}.

After sliding $H^2_-$ over $H^2_+$ in the obvious way, the 2-handle $H^2_+$ may be cancelled with the 1-handle, while $H^2_-$ becomes a 0-framed 2-handle attached to a trivial knot, which cancels together with a complementary 3-handle (because $M$ is a closed 4-manifold). Then there is a diffeomorphism $M' \cong M$ and we can regard $f'$ as a Lefschetz open book decomposition of $M$. We say that $f'$ is a \textsl{stabilization} of $f$.

In the figures that represent stabilizations of Lefschetz open book decompositions, we will depict the two parallel stabilizing vanishing cycles corresponding to critical points of opposite sign as a single curve for the sake of clarity.

\begin{definition}\label{doublestab}
A \textsl{double stabilization} of a given Lefschetz open book decomposition is the result of two consecutive stabilizations determined by two proper simple arcs in the regular fiber $F$ which meet transversely at a single point in $\Int F$.
\end{definition}

\begin{remark}
A double stabilization of a Lefschetz open book decomposition on $M$ with connected binding and fiber genus $g$ is again a Lefschetz open book decomposition on $M$ with connected binding and fiber genus $g+1$.
\end{remark}

\section{Some technical lemmas}\label{sec:technical_lemmas}

\begin{figure}[ht]
    \includegraphics[scale=1.2]{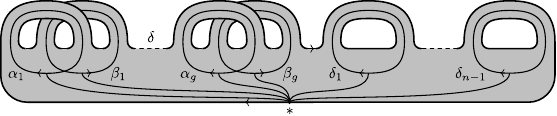}
    \caption{The fiber $F$ with a basis for $\pi_1(F)$.}\label{fig:surf_canonical}
\end{figure}

Throughout this section and Section \ref{sub:lefschetz_fibered_curves}, the regular fiber $F$ of any Lefschetz open book decomposition that we will consider will be represented in the canonical form as a compact connected oriented surface of genus $g\geq 0$ with $n\geq 1$ boundary components realized as a 2-disk with $2g + n - 1$ orientable bands embedded in $\R^3$ as in Figure \ref{fig:surf_canonical}, and endowed with the clockwise orientation inherited from the projection to $\R^2$. The figure also shows a choice of generators for the fundamental group
\[\pi_1(F) = \langle \alpha_1, \beta_1, \dots, \alpha_g, \beta_g, \delta_1, \dots, \delta_{n-1}\rangle.\]
Then the oriented boundary component of $F$ that contains the base point $*$ represents the class
\[\delta = [\alpha_1, \beta_1]\cdots [\alpha_g, \beta_g]\cdot \delta_1 \cdots \delta_{n-1} \in \pi_1(F).\]

We will not always take the base point in the boundary of $F$. The choice of the base point is immaterial for representing the homotopy class of $\Bd F$ when $\Bd F$ is connected.

Since the homomorphism $\pi_1(F) \to \pi_1(M)$ induced by the inclusion map is an epimorphism (see Remark \ref{surjective/rmk}), we can consider the $\alpha_i$, $\beta_i$ and $\delta_i$ as generators for $\pi_1(M)$.

\begin{figure}[ht]
    \includegraphics[scale=1.2]{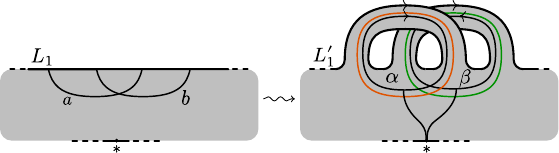}
    \caption{The generic configuration for the double stabilization of Lemma \ref{lemmastab61}. }\label{fig:lemma61}
\end{figure}

\begin{lemma}\label{lemmastab61}
    Let $f\colon M-L\to S^2$ be any Lefschetz open book decomposition of a closed connected oriented smooth 4-manifold $M$ with binding $L\subset M$ and regular page $F$. Let $a$ and $b$ be proper arcs in $F$ which intersect transversely at a single point in $\Int F$ as in Figure \ref{fig:lemma61}. If $a$ and $b$ are homotopic in $F$, relative to the endpoints, to two arcs in $\Bd F$, then the corresponding double stabilization $f' \colon M - L' \to S^2$ of $f$ has as binding a curve $L'$ which is isotopic to $L$ in $M$.
\end{lemma}

\begin{proof} We take the base point $*$ on $L_1 - (a\cup b)$. Let $L_1'$ be the connected component of $L'$ which is obtained from $L_1$ by the double stabilization. Then $L_1$ and $L_1'$ represent two elements of $\pi_1(M)$.

By referring to Figure \ref{fig:lemma61}, we have that $[L_1']$ is conjugate, in $\pi_1(M)$, to
\[[L_1]\alpha\beta\alpha^{-1}\beta^{-1}.\]
    
Since $\alpha$ and $\beta$ vanish in $\pi_1(M)$, as follows from the relations determined by the vanishing cycles, we have that $L_1$ and $L_1'$ are homotopic in $M$. If $L$ has other connected components, they are not affected by the double stabilization. Then $L$ is smoothly isotopic to $L'$ in $M$.
\end{proof}

\begin{lemma}\label{nullhomotopic}
    Let $f\colon M-L\to S^2$ be any Lefschetz open book decomposition of a closed connected oriented smooth 4-manifold $M$ with binding $L\subset M$ and regular page $F$. Then there exists a Lefschetz open book decomposition $f' \colon M - L' \to S^2$ with connected homotopically trivial binding $L'\subset M$ which is obtained from $f$ by performing $b_1(F) + 2 b_0(L) - 2$ stabilizations.
\end{lemma}

\begin{proof}
Let $n = b_0(L)$ be the number of connected components of $L$, and let $g$ be the genus of $F$. Then $b_1(F) = 2g + n - 1$.

If $n\geq 2$, we can perform $n-1$ suitable stabilizations on $f$ so that the resulting Lefschetz open book decomposition has connected binding and fiber genus $h = g+n-1$.

We subsequently perform $2h$ stabilizations as in Figure \ref{fig:stabbini}, where the stabilizing bands are placed in the bottom side of the regular page. Let $f' \colon M -L' \to S^2$ be the resulting Lefschetz open book decomposition, with regular page $F'$ and connected binding $L' = \Bd F'$.

\begin{figure}[ht]
    \includegraphics[scale=1.2]{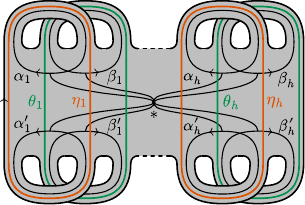}
    \caption{The vanishing cycles of the stabilizations performed in Lemma \ref{nullhomotopic}.}
        \label{fig:stabbini}
\end{figure}

The vanishing cycle $\eta_j$ yields the relation $\alpha_j = \alpha_j'$, while $\theta_j$ yields $\beta_j = \beta_j'$ for every $j = 1,\dots,h$.

The homotopy class $[L']$ of the binding is therefore trivial. Indeed,
\begin{align*}
    [L'] &= [\alpha_1,\beta_1]\cdots [\alpha_h,\beta_h][\beta_h',\alpha_h']\cdots[\beta_1',\alpha_1']\\
    &= [\alpha_1,\beta_1] \cdots [\alpha_h,\beta_h][\beta_h,\alpha_h]\cdots[\beta_1,\alpha_1] = 1.\qedhere
\end{align*}
\end{proof}

\begin{lemma}\label{algo}
    Let $f\colon M-L \to S^2$ be any Lefschetz open book decomposition of a closed connected oriented smooth 4-manifold $M$ with binding $L\subset M$, and let $\mu\in\pi_1(M)$ be any element. Then there exists a Lefschetz open book decomposition $f' \colon M - L' \to S^2$ with connected binding $L'\subset M$, obtained from $f$ by performing finitely many stabilizations, such that $\mu$ can be represented by a simple loop contained in a regular page of $f'$.
\end{lemma}
\begin{proof}
Let $F\subset M$ be the regular page of $f$ which contains the base point.

The proof is by induction on the length $n\geq 0$ of a factorization of $\mu$ as a product of generators $\alpha_j^{\pm 1}$ and $\beta_j^{\pm 1}$ for any $j = 1, \dots, g$.

The base of induction is $n = 0$. In this case $\mu = 1$ and the conclusion is immediate.
    
Now we deal with the inductive step for $n\geq 1$. We write $\mu=\mu'\mu''$ where $\mu'$ is a word of length $n-1$ that can be represented by a simple closed oriented loop $u'$ in the regular page of a certain stabilization $f_1\colon M - L_1\to S^2$ of $f$, and $\mu''$ is any generator $\alpha_j^{\pm 1}$ or $\beta_j^{\pm 1}$.

We consider a rightmost arc of $u'$ with respect to the abscissa in the planar projection.
The double stabilization depicted in Figure \ref{fig:orientstab}, \begin{figure}[ht]
\includegraphics[scale=1.2]{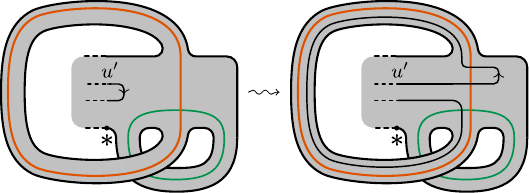}
       \caption{This stabilization can
be used to switch the orientation of a rightmost arc from
upwards to downwards and vice versa.}
            \label{fig:orientstab}
\end{figure} 

can be used to switch the orientation of such a rightmost arc of $u'$ from upwards to downwards and vice versa.

Next, we perform a double stabilization as in Figure \ref{fig:cbs1}. 

\begin{figure}[htb]
       \includegraphics[scale=1.2]{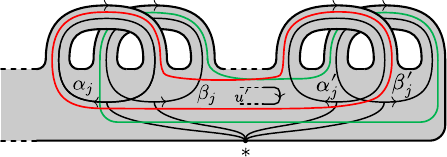}
       \caption{Case $\mu'' = \alpha_j^{-1}$.}
            \label{fig:cbs1}
\end{figure}

The stabilizing vanishing cycles yield the relations $\alpha'_j = {\alpha}_j^{-1}$ and $\beta'_j = {\beta}_j^{-1}$.

If $\mu''=\alpha_j^{-1}$, we perform the band sum between $u'$ and the loop $\alpha'_j$, which yields the simple loop $u$ of Figure \ref{fig:cbs2}. By construction, $u$ represents $\mu$.

\begin{figure}[htb]
       \includegraphics[scale=1.2]{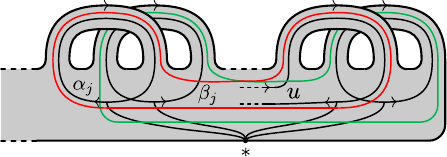}
       \caption{The band sum.}
            \label{fig:cbs2}
\end{figure}

If $\mu'' = \beta_j^{-1}$, we proceed similarly by performing the band sum between $u'$ and $\beta'_j$.

The cases $\mu'' = \alpha_j$ and $\mu'' = \beta_j$ can be addressed similarly with the rightmost arc of $u'$ oriented upwards.
\end{proof}
\FloatBarrier
\begin{lemma}\label{separating}
    Let $f\colon M-L \to S^2$ be a Lefschetz open book decomposition of a closed connected oriented smooth 4-manifold $M$ with binding $L\subset M$, and consider $k\geq 1$ elements
    $\mu_1,\dots,\mu_k\in\pi_1(M)$. Then there exists a Lefschetz open book decomposition $f'\colon M - L'  \to S^2$ with connected binding $L'\subset M$, obtained from $f$ by performing finitely many stabilizations, such that the conjugacy classes of $\mu_1,\dots, \mu_k$ can be represented by pairwise disjoint simple loops $u_1,\dots, u_k$, respectively, contained in the interior of a regular page of $f'$.
  \end{lemma}
\begin{proof}
Up to stabilizations we can assume that $L$ is connected, and let $F$ be the regular page of $f$. Let $g$ be the genus of $F$.

The proof will be by induction on $k \geq 1$.
The case $k=1$ is addressed in Lemma \ref{algo}.
    
Now let $k\geq 2$. Let $f_1 \colon M - L_1\to S^2$ be a Lefschetz open book decomposition of $M$ with connected binding $L_1$, which is obtained from $f$ by performing finitely many stabilizations, such that the conjugacy classes of $\mu_1, \dots, \mu_{k-1}$ can be realized by pairwise disjoint simple loops $u_1, \dots, u_{k-1}$ contained in a regular fiber $F_1$.

The stabilizations depicted in Figure \ref{fig:cbs1} can be subsequently performed for all $j = 1, \dots, g$, in the rightmost part of the surface $F_1$. We then obtain generators $\alpha'_j$ and $\beta'_j$, for $j = 1, \dots, g$.

Then $\mu_k$ can be expressed as a word in the generators $\alpha'_j$ and $\beta'_j$. By applying the argument in the proof of Lemma \ref{algo} once again, we then obtain the desired simple loop $u_k$ that represents the conjugacy class of $\mu_k$, and which is disjoint from $u_1, \dots, u_{k-1}$.

The resulting regular page has $k$ groups of generators with the $i$-th one used to represent $u_i$ as a word, for $i = 1,\dots, k$.
\end{proof}

\begin{lemma}\label{perturbarc}
    Let $f\colon M-L\to S^2$ be any Lefschetz open book decomposition with binding $L\subset M$, and let $F\subset M$ be any regular page of $f$. Let $\gamma_0\colon [0,1]\to M$ be a smooth path whose endpoints are in $L$. Then there exists a smooth path $\gamma_1 \colon[0,1]\to M$ such that
    \begin{enumerate}
        \item $\gamma_0$ and $\gamma_1$ are homotopic relative to the endpoints;
        \item $\gamma_1([0,1]) \subset F;$
        \item $\gamma_1\colon [0,1]\to F$ has non-vanishing derivative and has at most finitely many self-transverse double points in the interior as the only possible singularities.
    \end{enumerate}
\end{lemma}
\begin{proof}
    Let $U\subset M$ be a closed tubular neighborhood of $L$ where $f$ is equivalent to the projection $q_L$ as in Definition \ref{LOB/def}.
    Up to homotopy relative to the endpoints we can assume that $\gamma_0$ does not intersect any singular fiber of $f$ away from the endpoints, and moreover \[\gamma_0([0,a]\cup[b,1])\subset U\cap F\] for some $0<a<b<1$.

    The restriction $f_0=f|_{M_0}\colon M_0\to S^2$ is a Lefschetz fibration with regular fiber $F$ on $M_0 = M - \Int U$. The path \[\overline\gamma_0 = f\circ\gamma_0|_{[a,b]} \colon [a,b] \to S^2\] is in fact a loop, with $\overline\gamma(a) = \overline\gamma(b) = y_0\in S^2$, and so we can regard $\overline\gamma$ as a continuous map \[\overline\gamma \: S^1 \to S^2,\] up to an identification $S^1 \cong [a,b]/\{a,b\}$.
    
    Let $\Gamma \colon D^2 \to S^2$ be a continuous extension of $\overline\gamma$. Up to a base point preserving perturbation we can assume that $\Gamma$ is a smooth map which is transversal to $f_0$.

   Now we take the pullback 
   \[\widetilde{f_0}=\Gamma^*(f_0)\colon W\to D^2,\]
   of $f_0$ via $\Gamma$, which is a Lefschetz fibration over the disk with regular fiber $F$ on a certain connected oriented smooth 4-manifold $W$ (see \cite{Z2012}), together with a fibered smooth map $\widetilde\Gamma \colon W \to M_0$ that fits in the following commutative diagram
   \[\begin{tikzcd}[column sep=4ex, row sep=4ex]
    {[a,b]} \arrow[r, "\widetilde{\gamma}_0"]
     & W \arrow[r, "\widetilde{\Gamma}"] \arrow[d, "\widetilde{f}_0"']
      & M_0 \arrow[d, "f_0"] \\
     & D^2 \arrow[r, "\Gamma"']
      & S^2,
    \end{tikzcd}\]
    where $\widetilde\gamma_0$ is the pullback of $\gamma_0|_{[a,b]}$.

   There is a diffeomorphism $W \cong (F\times D^2)\cup\{2\text{-handles}\}$, so we can homotope $\widetilde\gamma_0$, relative to the endpoints, so that it does not pass through the 2-handles. We can then subsequently homotope it, relative to the endpoints, in such a way that it takes values in the fiber $F$, via a homotopy equivalence $F\times D^2 \simeq F$, and let $\widetilde\gamma_1 \colon [a,b] \to W$ be the resulting path.

   Finally, we define $\gamma_1 \colon [0,1] \to F$ by $\widetilde\Gamma \circ \widetilde\gamma_1$ on $[a,b]$ and by $\gamma_0$ on $[0,a] \cup [b,1]$, perturbed so that it is smooth, regular and self-transverse as desired.
\end{proof}

\section{Proof of Theorem A}\label{sub:lefschetz_fibered_curves}
\begin{proof}
If there is a Lefschetz open book decomposition on $M$ with binding $L$, then $L$ is the oriented boundary of a regular page and so its integral homology class vanishes.

Next we prove the converse.
Recall that any two smooth embeddings $\varphi_1, \varphi_2 \colon\sqcup_n S^1 \hookrightarrow M$ are smoothly isotopic to each other if and only if they are homotopic to each other \cite[Example 4.1.3]{GS1999}. We use this fact to represent isotopy classes of closed oriented curves in $M$ by conjugacy classes in $\pi_1(M)$.

Let $L = L_1 \cup \dots \cup L_n \subset M$ be any closed oriented smooth null-homologous curve with $n$ connected components $L_1, \dots, L_n$.

We want to prove that there is a Lefschetz open book decomposition of $M$ with binding $L$. We will proceed by induction on $n\geq 1$.

\subsection*{Base of induction} Let $n=1$. In this case, $L$ is connected and it can be represented by the conjugacy class of an element \[\lambda = [\mu_1, \nu_1] \cdots  [\mu_k, \nu_k] \in [\pi_1(M),\pi_1(M)],\] for some natural number $k \geq 1$ and for certain elements $\mu_1, \nu_1,\dots, \mu_k,\allowbreak \nu_k\in \pi_1(M)$.

Let $g_0\colon M-K_0 \to S^2$ be a Lefschetz open book decomposition of $M$ with binding $K_0 \subset M$ and regular page $F_0 \subset M$, whose existence is guaranteed by Theorem \ref{EFthm:label} of Etnyre and Fuller.

By Lemma \ref{separating} we can represent the classes $\mu_j$ and $\nu_j$ by simple oriented loops $u_j$ and $v_j$ in the regular page $F_1$ of a certain stabilization $g_1$ of $g_0$, for every $j = 1,\dots, k$.

In a planar diagram of $F_1$ we can assume that, up to further suitable double stabilizations as in Figure \ref{fig:orientstab} above, a rightmost vertical arc of $u_j$ is oriented upwards, while a rightmost vertical arc of $v_j$ is oriented downwards. Let $g_2 \colon M-K_2 \to S^2$ be such stabilization.

At this point, by Lemma \ref{nullhomotopic}, we can stabilize $g_2$ so that the binding becomes connected and null-homotopic, and let $g_3 \colon M - K_3 \to S^2$ be the resulting Lefschetz open book decomposition with binding $K_3$ and regular page $F_3$.

Next we add $k$ pairs of bands to $F_3$ as in Figure \ref{fig:lf1}, where we have pushed the curves $u_j$ and $v_j$ close to the $j$-th pair of bands.

\begin{figure}[htb]
       \includegraphics[scale=1.2]{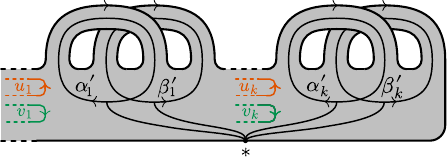}
       \caption{Bands added to $F_3$.}
            \label{fig:lf1}
\end{figure}

We stabilize $2k$ times the Lefschetz open book decomposition $g_3$ as in Figure \ref{fig:lf2} by using as stabilizing vanishing cycles the curves $\eta_1, \theta_1, \dots, \eta_k, \theta_k$, where $\eta_j$ is the obvious band sum of $u_j$ and the simple loop $\alpha_j'$, while $\theta_j$ is the obvious band sum of $v_j$ and the simple loop $\beta_j'$, for every $j=1,\dots, k$. Let $g_4 \colon M-K_4 \to S^2$ be the resulting Lefschetz open book decomposition with binding $K_4$ and regular page $F_4$.

\begin{figure}[htb]
       \includegraphics[scale=1.2]{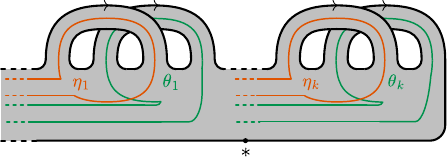}
       \caption{The Lefschetz open book decomposition $g_4$.}
            \label{fig:lf2}
\end{figure}

At this point, the curve $u_j$ is represented by the conjugacy class of $\alpha_j'$, and $v_j$ is represented by the conjugacy class of $\beta_j'$. Therefore, the homotopy class of $K_4$ is $\lambda$, and so $L$ is ambiently isotopic to the binding $K_4$.

\subsection*{Inductive step} Now let $n\geq 2$ and assume the inductive hypothesis.

We consider a smooth simple arc $\tau \subset M$ which connects a point of $L_{n-1}$ with a point of $L_n$, and which does not intersect $L$ elsewhere. Let $T \subset M$ be an oriented band which has $\tau$ as its core, along with an identification $\psi \colon T \overset{\cong\ }{\to} [-1,1] \times [-1,1]$, such that $\tau$ corresponds to $[-1,1] \times \{0\}$, $T \cap L_{n-1}$ corresponds to $\{-1\} \times [-1,1]$, $T\cap L_n$ corresponds to $\{1\} \times [-1,1]$, and $T$ does not intersect $L$ elsewhere. Moreover we can choose $T$ so that the orientation of $T\cap L$ as part of $\Bd T$ is opposite to the orientation of $L$. Let also $\sigma \subset T$ be the co-core of $T$, namely the arc corresponding to $\{0\} \times [-1,1]$ via the identification $\psi$.

We can perform the oriented band sum of $L_{n-1}$ and $L_n$ along $T$, and let $L_{n-1}'$ be the resulting curve. Then \[L' = L_1 \cup \dots \cup L_{n-2} \cup L_{n-1}'\] is a closed oriented smooth curve with $n-1$ connected components and moreover, $[L'] = [L] = 0$ in $H_1(M)$. The arc $\sigma$ connects two points of $L_{n-1}'$, and every oriented band operation on $L'$ along $\sigma$ yields a curve homotopic (hence isotopic) to $L$.

By the inductive hypothesis there exists a Lefschetz open book decomposition \[f'\colon M-L'\to S^2,\]
 with binding $L'$ and regular page $F'\subset M$.

Lemma \ref{perturbarc} guarantees that $\sigma$ is homotopic (relative to the endpoints) to a smooth properly immersed arc $\sigma' \subset F'$ whose only singularities are finitely many transversal double points, if any. Let $a$ and $b$ be the endpoints of $\sigma'$.

If $\sigma'$ has double points, we will remove them without modifying its relative homotopy class. We start by ordering the double points of $\sigma'$ in the order they appear along $\sigma'$, starting from $a$. We then perform a double stabilization $f'' \colon M -L'' \to S^2$ of $f'$, with regular page $F''$ and binding $L''$, as in the left part of Figure \ref{fig:arco2}. We can homotope the intersecting arcs of $\sigma'$ over a disk that bounds a stabilizing vanishing cycle, and up to isotopy in $M$ we can arrange the arc as in the right part of Figure \ref{fig:arco2}. We obtain a proper simple arc $\sigma''$ which is homotopic (hence isotopic) relative to the endpoints to $\sigma'$ in $M$, and moreover $\sigma''$ is contained in the regular page $F''$.

\begin{figure}[htb]
       \includegraphics[scale=1.2]{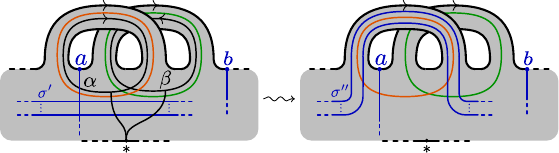}
       \caption{Remove the singularities without modifying the relative homotopy class.}
            \label{fig:arco2}
\end{figure}

By Lemma \ref{lemmastab61}, $L''$ is isotopic to $L'$ in $M$.
Notice that the double stabilization from $f'$ to $f''$ modifies (up to isotopy) only $L'_{n-1}$ into a curve $L''_{n-1}$, while $L_i$ remains unchanged for all $i = 1,\dots, n-2$, so \[L'' = L_1\cup \dots \cup L_{n-2} \cup L''_{n-1}.\]

Let $f\colon M-L''' \to S^2$ be the stabilization of $f''$ determined by the arc $\sigma'' \subset F''$, with regular page $F'''$ and binding $L'''$. It turns out that the components $L_1, \dots, L_{n-2}$ are not affected by this last stabilization, while $L_{n-1}''$ splits into two components $L_{n-1}'''$ and $L_n'''$, so \[L''' = L_1\cup \dots \cup L_{n-2} \cup L'''_{n-1} \cup L'''_n.\]

Let $\sigma'''$ be the core of the stabilizing band. This is an arc in $F'''$ with endpoints in $L''_{n-1}$. So, one of the two vanishing cycles of the last stabilization is $\sigma'' \cup \sigma'''$. It follows that $\sigma''$ is homotopic (hence isotopic), relative to the endpoints, to $\sigma'''$, see Figure \ref{sigma:fig}. Therefore, the curve $L'''_{n-1} \cup L'''_n$ is homotopic to $L_{n-1} \cup L_n$, and so $L'''$ is isotopic to $L$.\qedhere

\begin{figure}[htb]
       \includegraphics[scale=1.2]{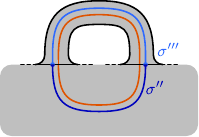}
       \caption{Homotopy between $\sigma''$ and $\sigma'''$.}
            \label{sigma:fig}
\end{figure}
\end{proof}

\end{document}